\overfullrule=0pt
\input amssym
\def\Q{{\Bbb Q}}
\def\Z{{\Bbb Z}}
\def\P{{\Bbb P}}
\def\T{{\cal Z}}
\def\Cent{{\rm Cent}}
\def\id{{\rm id}}
\def\Out{{\rm Out}}
\def\F{{\hat{F}}}

\def\GT{{\widehat{GT}}}
\font\titlefont=cmbx10 at 14pt
\font\titlemath=cmmib10 at 14pt
\font\titleex=cmex10 at 14pt
\def\bigGTsymbol#1{%
  \ifvmode\leavevmode\fi
  \hbox{\textfont1=\titlemath \textfont3=\titleex $#1$}}
\def\bigGThat{\bigGTsymbol{\widehat{GT}}}
\def\bigGTunderline{\bigGTsymbol{\underline{GT}}}
\ \vskip 1cm
\centerline{\titlefont Closed open problems on profinite \bigGThat}
\vskip .5cm
\centerline{\bf Leila Schneps\footnote{$^*$}{\rm Sorbonne University, Paris. The author takes
full responsibility for the contents of this paper.} with ChatGPT\footnote{$^{**}$}{\rm ChatGPT 6.3 Astra Pro}}
\vskip .8cm
\narrower{\narrower{{\bf Abstract.} The aim of the present text is to follow the progress 
of AI in solving longstanding open problems concerning the profinite
Grothendieck-Teichm\"uller group $\GT$, adding new results as
they appear. In order to bring out the new arguments, we make
no effort to be self-contained, but simply cite known results
whenever they are used. We give streamlined, minimalist proofs of the
results obtained by AI, simplifying or strengthening them when possible.}\par }\par
\vskip .8cm
\noindent {\bf Table of Contents as of December 26, 2026} 
\vskip .5cm
\noindent{\bf I. \ \ The monoid $\underline{GT}$ is equal to the group $\GT$.} (2 pages)
\vskip .3cm
\noindent{\bf II. \ $\GT$ acts on the full Teichm\"uller tower in all genera.} (4 pages)
\vskip .2cm
\noindent{\bf III.  The pentagon relation implies the hexagon relation in $\GT$.} (12 pages)
\vskip .1cm
\S 1. The hexagon on involutions comes for free
\vskip .1cm
\S 2. The four key identities from the pentagon
\vskip .1cm
\S 3. Proof of the main theorem: pentagon implies hexagon
\vskip .1cm
\S 4. $\lambda$ is a unit
\vfill\eject
\ \vskip .5cm
\centerline{{\titlefont I. The monoid \bigGTunderline \ is equal to the group \bigGThat}}
\vskip .5cm
{\narrower{\narrower{\noindent The question of whether the invertibility condition in the
definition of $\widehat{GT}$ is redundant was posed in [LS],
2006.  An affirmative answer was posted on Hexagon on
25 November 2026 [AI1], of which a streamlined version is given here.}\par}\par}
\vskip .5cm
Let $\underline{GT}_0$ denote the set of pairs $(\lambda,f)\in \hat\Z^*\times \F'_2$ 
(where $\F_2$ denotes the profinite free group on two generators and $\F'_2$ denotes
its derived subgroup) satisfying the defining relations 
\vskip .2cm
\noindent ${\rm (I)}\qquad \ \ f(x,y)f(y,x)=1$
\vskip .2cm
\noindent ${\rm (II)}\qquad f(x,y)x^mf(z,x)z^mf(y,z)y^m=1$
\vskip .2cm
\noindent with $m=(\lambda-1)/2$ and $xyz=1$. Each element of $\underline{GT}_0$ defines an endomorphism of 
$\F_2$ by
$$x\mapsto x^\lambda,\ \ \ \ y\mapsto f(y,x)y^\lambda f(x,y),\eqno({\rm I.1})$$
and equipping $\underline{GT}_0$ with the multiplication corresponding to composition of
endomorphisms makes it into a monoid.  

The subset of pairs $(\lambda,f)\in\underline{GT}_0$ such that (I.1) is an automorphism forms a profinite group inside the monoid $\underline{GT}_0$, denoted by $\widehat{GT}_0$ (cf. [D], §4, p. 846, or [HS], §1.3, Thm. 2 and the remark following). Thus the inverse of an automorphism satisfying (I) and (II) also satisfies these relations.

Adding the famous pentagon relation (in the profinite pure mapping class group $\hat\Gamma_{0,5}$)
\vskip .2cm
\noindent ${\rm (III)}\qquad f(x_{12},x_{23})f(x_{34},x_{45})f(x_{51},x_{12})f(x_{23},x_{34})f(x_{45},x_{51})=1$
\vskip .2cm
\noindent to relations (I) and (II) defines a submonoid $\underline{GT}$ of 
$\underline{GT}_0$ (cf. [D], §4, pp. 845-846). Since the pentagon is a closed condition
and every closed submonoid of a 
profinite group is a subgroup, the intersection $\GT=\underline{GT}\cap\GT_0$ 
is a profinite subgroup of $\widehat{GT}_0$.
\vskip .3cm
\noindent {\bf Theorem I.1.} [AI1] {\it Every element of $\underline{GT}_0$ and a fortiori every
element of $\underline{GT}$ is invertible. In particular $\underline{GT}_0=\GT_0$ and
$\underline{GT}=\GT$.}
\vskip .2cm
\noindent {\bf Proof.} Let $z=(xy)^{-1}\in \F_2$. It is known that an element of 
$\underline{GT}_0$ acting on $x,y$ as in (I.1) necessarily acts on $z$ by
$$z\longmapsto x^mf(z,x)z^\lambda f(x,z)x^{-m},$$
where the calculation uses only relations (I) and (II) and does not require invertibility 
(cf. [D], §4, p. 846 and [HS], \S 1.3, equation (7) and the preceding calculation). The following Proposition thus
allows us to conclude the proof.
\vskip .2cm
\noindent {\bf Proposition I.2.} {\it Let $\varphi$ be a continuous endomorphism of 
$\F_2$ acting by
$$\varphi(x)=ax^\lambda a^{-1},\ \ \ 
\varphi(y)=by^\lambda b^{-1},\ \ \ 
\varphi(z)=cz^\lambda c^{-1}.$$
Then if $\lambda\in \hat\Z^*$, $\varphi$ is an automorphism.}
\vskip .2cm
\noindent {\bf Proof.} Suppose that $\varphi$ is not surjective. Since its image is 
closed, it is contained in a proper open subgroup $U$ of $\widehat F_2$. Let $S$
be the thrice-punctured sphere, and identify $F_2$ with $\pi_1(S,q)$ for some base point
$q$, so that $x,y,z$ represent loops based at $q$ winding around the three punctures,
and $\F_2$ is the profinite completion of $\pi_1(S,q)$.  Then $U_0:=U\cap F_2$ corresponds 
to a pointed finite cover $S'\to S$ where $S'$ is equipped with a base point $q'$ 
above $q$.

Since $\lambda$ is a unit, we have $axa^{-1},byb^{-1},czc^{-1}\in U$. Because the discrete
group $F_2$ is dense in $\F_2$, there is a non-empty intersection $F_2\cap Up$ for
every $p\in \F_2$. Choose $a'=u_1a\in F_2\cap Ua$, $b'=u_2b\in F_2\cap Ub$ and 
$c'=u_3c\in F_2\cap Uc$. Then
$a'x^\lambda {a'}^{-1}=u_1ax^\lambda a^{-1}u_1^{-1}\equiv ax^\lambda a^{-1}$ in 
$U^{\rm ab}$, and the same for $b'$ and $c'$, and we have
$$\eqalign{1&=\varphi(xyz)=\varphi(x)\varphi(y)\varphi(z)\cr
&=ax^\lambda a^{-1}\cdot by^\lambda b^{-1}\cdot cz^\lambda c^{-1}\cr
&\equiv a'x^\lambda {a'}^{-1}\cdot b'y^\lambda {b'}^{-1}\cdot c'z^\lambda {c'}^{-1}\cr
&\equiv (a'x{a'}^{-1}b'y{b'}^{-1}c'z{c'}^{-1})^\lambda}$$
where $\equiv$ denotes equality in $U^{\rm ab}$, so since $\lambda$ is invertible,
$$a'x{a'}^{-1}\cdot b'y{b'}^{-1}\cdot c'z{c'}^{-1}\equiv 1\hbox{  in  }U^{\rm ab}.\eqno({\rm I.2})$$

Now, identifying $F_2$ with $\pi_1(S,q)$ as above, the elements $a',x$ are identified 
with actual loops on $S$ based at $q$, so they can be lifted to paths on $S'$ starting
at $q'$. The fact that $a'x{a'}^{-1}$ lies in $U_0\simeq \pi_1(S',q')$ 
shows that this element is a loop on $S'$. If we lift the loop ${a'}^{-1}$ from $S$
to the path on $S'$ starting at $q'$, it will end at some point $q''$ in $S'$ lying 
above $q$. Then the lift of $x$ to a path on $S'$ starting at $q''$ must necessarily 
also end at $q''$ because it must be followed by the path $a'$ ending at $q'$, which
must start at $q''$ (since ${a'}^{-1}$ goes from $q'$ to $q''$). Therefore the loop
$a'x{a'}^{-1}$ starting at $q$ and winding once around a puncture $p$ on $S$ lifts to a 
loop on $S'$ starting at $q'$ and winding once around a puncture $p'$ above $p$. The
same holds for the loops $b'y{b'}^{-1}$ and $c'z{c'}^{-1}$.

The fundamental group $U_0=\pi_1(S',q')$ is subject to a single well-known relation of the
form $\prod_{i=1}^g (a_i,b_i)c_1\cdots c_n=1$, where the $c_i$ are loops winding once 
around the different punctures of $S'$. Thus apart from all commuting with each other,
the generators of $U_0^{\rm ab}$ are subject to the single relation $c_1\cdots c_n=1$. 
Since $U=\widehat{U_0}$, the presentation of $U_0^{\rm{ab}}$ gives a profinite 
presentation of $U^{\rm{ab}}$ with the same generators and relation. Thus 
by (I.2), we must have $n=3$, and 
$S'$ has exactly three punctures lying respectively above the three punctures of $S$.  
But since $x$ has a closed lift to $S'$ (starting at $q''$ as above), its monodromy 
permutation has a fixed point. Since there is exactly one puncture of $S'$ above the 
puncture corresponding to $x$, this permutation consists of a single cycle. 
Hence the degree of the covering is one, so $S'=S$, $U_0=F_2$ and $U=\F_2$.
Thus $\varphi$ is surjective, and hence an automorphism since finitely generated profinite groups are Hopfian. \hfill{$\square$}
\vfill\eject
\vskip .5cm
\centerline{\titlefont II. \bigGThat \ acts on the full Teichm\"uller tower in all genera.} 
\vskip .5cm
{\narrower{\narrower {\noindent 
The discovery by H.~Nakamura in 1996 in [N] of a new relation (IV)
satisfied by elements of the absolute Galois group 
$G_\Q$, in addition to the known relations (I), (II) and (III) of $\GT$,
led to the question of whether (IV) held for all elements of $\GT$. 
In [LNS] (1997), P.~Lochak, H.~Nakamura and the author introduced the
subgroup ${\rm I}\!\Gamma$ of $\GT$ defined by (IV) and an additional
relation (III$'$) also proved by Nakamura to hold for $G_\Q$,
and explicitly raised the question of whether this subgroup
was equal to $\GT$. A proof that all elements of $\GT$
satisfy relation (IV) was posted on Hexagon on 23 November
2026 [AI2], followed on 24 November by a proof of
relation (III$'$), thus answering the question raised
in [LNS] in the affirmative. 
Here we adapt and simplify the proof of (IV) in [AI2] to
show that every element of $\GT$ satisfies the stronger
relation (IV$'$) introduced in [NS] (2000). 
We concentrate on (IV$'$) because it implies (IV), which
in turn implies (R$'$), the generalization in [NS] of
relation (R) of [HLS]. This suffices to obtain an action
of $\GT$ on the full Teichm\"uller tower of profinite mapping
class groups in all genera, without using (III$'$).  }\par}\par}
\vskip .5cm
For $F=(\lambda,f)\in\GT$, we let $\rho_2(F)=-A_F(-1,1)$ denote the extension to 
$\GT$ of the Kummer cocycle associated to the roots of $2$, as defined in the last 
paragraph of \S 5 of [NS], where $A_F$ is the metabelian invariant defined in equation 
(5.2) of [NS].
\vskip .3cm
\noindent {\bf Theorem II.1.} (after [AI2]) {\it Let $F=(\lambda,f)\in \GT$. Then
$(\lambda,f)$ satisfies the following relations in the mapping class group
$\hat\Gamma_{0,[4]}$:
$$f(\sigma_1,\sigma_2^2)=\sigma_2^{4\rho_2(F)}f(\sigma_1^2,\sigma_2^2)\sigma_1^{2\rho_2(F)}\eqno({\rm IV'})$$
and
$$f(\sigma_1,\sigma_2^4)=
\sigma_2^{8\rho_2(F)}f(\sigma_1^2,\sigma_2^2)
\sigma_1^{4\rho_2(F)}(\sigma_1\sigma_2)^{-6\rho_2(F)}.\eqno({\rm IV})$$
In particular, every element of $\GT$ gives an outer automorphism of the 
Teichm\"uller tower consisting of profinite mapping class groups in all genera, 
equipped with the point-erasing and subsurface-inclusion homomorphisms between them.}
\vskip .2cm
\noindent {\bf Proof.}  It is already known that if $(\lambda,f)\in \GT$ satisfies 
relation (IV) then it acts on the full Teichm\"uller tower. We briefly recall that
argument here.  Let $N$ denote the set of elements $F=(\lambda,f)\in \GT$ with $\lambda=1$ 
and $\rho_2(F)=0$, which also satisfy relation (IV), which reduces to
$$f(\sigma_1,\sigma_2^4)=f(\sigma_1^2,\sigma_2^2)\eqno({\rm II.1})$$ 
for these elements.
It is shown in [S2], p. 670, that this relation, together with the pentagon relation, 
implies relation (R) of [HLS], and it is shown in [HLS] that elements of $\GT$ with
$\lambda=1$ satisfying (R) give outer automorphisms of the full Teichm\"uller tower in all
genera, so all elements of $N$ do. Now, let $F=(\lambda,f)$ be any element of $\GT$,
and let $\sigma\in {\rm Gal}(\overline{\Q}/\Q)$ be any Galois element with cyclotomic
character $\lambda^{-1}$. Let $F_0$ be the product of $\sigma$ and $F$ in $\GT$, so that
$F_0$ has $\lambda=1$. Then $\rho_2(F_0)\in 2\widehat{\Z}$. Since the image of the Kummer 
character $\rho_2$ on ${\rm Gal}(\overline{\Q}/\Q^{\rm ab})$ 
is precisely $2\widehat{\Z}$, we can multiply $F_0$ by a second suitable Galois element 
$\tau$ to obtain an element $F_1\in \GT$ with $\lambda=1$ and $\rho_2(F_1)=0$. The
first part of the theorem shows that $F_1$ also satisfies (IV), i.e.~(II.1), so $F_1$
gives an outer automorphism of the full Teichm\"uller tower. Since all elements of
${\rm Gal}(\overline{\Q}/\Q)$ also give such outer automorphisms, $F$ also does.

\vskip .2cm
Now let us show that $F=(\lambda,f)\in \GT$ satisfies relation (IV$'$), which
will imply that it satisfies relation (IV). Let $\hat\Gamma_{0,4}\subset
\hat\Gamma_{0,[3]+1}\simeq \hat B_3/\langle (\sigma_1\sigma_2)^3\rangle$ 
be subgroups of the full mapping class group $\hat\Gamma_{0,[4]}$. The
second one is generated by elements $\sigma_1,\sigma_2$ and the first is
the pure mapping class group, which is free on two generators
$x=\sigma_1^2,y=\sigma_2^2$.
Let $\hat R$ be the profinite group 
$\hat R=\langle d,e\,|\,(de)^2=1\rangle$. There are two natural homomorphisms 
from $\hat\Gamma_{0,4}$ to $\hat R$: the first comes from identifying
$\hat R$ with the subgroup $\hat\Gamma_{0,1+[2]+1}=\langle d=\sigma_1,e=\sigma_2^2\rangle\subset \hat\Gamma_{0,[4]}$, so that we have the inclusion
$$\hat\Gamma_{0,4}=\langle \sigma_1^2,\sigma_2^2\rangle \hookrightarrow \hat R=\langle \sigma_1,\sigma_2^2\rangle\subset \hat\Gamma_{0,[3]+1}=\langle \sigma_1,\sigma_2\rangle,\eqno({\rm II.2})$$
and the second is the quotient map
$$\phi:\hat\Gamma_{0,4}\rightarrow\!\!\!\!\rightarrow \hat R\eqno({\rm II.3})$$
given by $x\mapsto d$, $y\rightarrow e$, with kernel
the closed normal subgroup $N$ generated by $(xy)^2$.

\vskip .1cm
Let $F$ denote the standard automorphism of $\hat\Gamma_{0,[3]+1}$ associated
to $(\lambda,f)\in\widehat{GT}$ given by
$$\sigma_1\mapsto \sigma_1^\lambda,\ \ \ \sigma_2\mapsto 
f(\sigma_2^2,\sigma_1^2) \sigma_2^\lambda f(\sigma_1^2,\sigma_2^2).\eqno({\rm II.4})$$
It restricts to an automorphism $F$ of $\hat\Gamma_{0,4}$ given by
$$x\mapsto x^\lambda,\ \ \ y\mapsto f(y,x) y^\lambda f(x,y).\eqno({\rm II.5})$$
Observe that merely by relations (I) and (II), $F$ preserves the closed 
normal subgroup generated by $(xy)^2$ in $\hat\Gamma_{0,4}$, since
these relations imply that setting $z=(xy)^{-1}$, we have $F(z)=
x^m f(z,x)z^\lambda f(x,z)x^{-m}$ with $m=(\lambda-1)/2$. 
Therefore the automorphism $F$ of
$\hat\Gamma_{0,4}$ of (II.5) passes to the quotient 
$\hat\Gamma_{0,4}/N$, and by (II.3) this gives an 
automorphism $F_R$ of $\hat R$, given by
$$F_R(d)=d^\lambda, \ \ F_R(e)=f(e,d)e^\lambda f(d,e).\eqno({\rm II.6})$$
But also, the action (II.4) restricts, via the inclusion (II.2), to an 
automorphism $F'_R$ of $\hat R$ given by
$$F'_R(d)=d^\lambda,\qquad F'_R(e)=f(e,d^2)e^\lambda f(d^2,e).\eqno({\rm II.7})$$
The main ingredient in the proof is the following lemma, proved
at the end of this section.

\vskip .3cm
\noindent {\bf Lemma II.2.} {\it The two automorphisms $F_R$ and $F'_R$ of $\hat R$
coincide in ${\rm Out}(\hat R)$.}

\vskip .2cm
By the Lemma, since $F_R(d)=F'_R(d)=d^\lambda$ by (II.6) and (II.7), we must have
$$F_R={\rm inn}(c)\circ F'_R\eqno({\rm II.8})$$
where $c$ lies in ${\rm Cent}_{\hat R}(d)$. But in fact, 
by Herfort-Ribes [HR] applied to the free profinite product decompositions
$$\hat R=\langle d\rangle\amalg\langle de\rangle=\langle e\rangle\amalg
\langle de\rangle,$$
we have
$${\rm Cent}_{\hat R}(d)=\langle d\rangle,\ \ \ 
{\rm Cent}_{\hat R}(e)=\langle e\rangle\eqno({\rm II.9})$$
Thus $F_R={\rm inn}(d^{-p})\circ F'_R$,
so on $e$ we have
$$f(e,d)e^\lambda f(d,e)=d^{-p}f(e,d^2)e^\lambda f(d^2,e)d^p,\eqno({\rm II.10})$$
so 
$$f(d,e)=e^qf(d^2,e)d^p\eqno({\rm II.11})$$
with $p,q\in \hat{\Z}$.
Passing to the abelianization 
$${\hat R}^{\rm{ab}}=\langle \bar{d},\bar{e}\,|\,
(\bar{d},\bar{e})=1,\ (\bar{d}\bar{e})^2=\bar{d}^2\bar{e}^2=1\rangle,$$
we see that since $f$ belongs to the derived subgroup of the free profinite 
group, the images of both $f(d,e)$ and $f(d^2,e)$ in $\hat R^{\rm{ab}}$
are equal to 1, so $\bar{e}^q\bar{d}^p=1$, which means that
$p=q\in 2\hat{\Z}$.

\vskip .2cm
Finally, we show that $p=2\rho_2(F)$ by reducing (II.11) in the abelianization of 
$\widehat\Gamma_{0,4}$ and comparing with [NS], equation (5.3).
Thus, identifying as above $d=\sigma_1$, $e=\sigma_2^2$, (II.11) becomes
exactly the relation (IV$'$) in the statement of the theorem.
It is shown in [NS] (Thms 2.1,2.2) that (IV$'$) implies (IV),
by exchanging $d$ and $e$, and applying relation (I). \hfill{$\square$}

\vfill\eject
\noindent {\bf Proof of Lemma II.2.} 
We begin by citing the following theorem.

\vskip .2cm
\noindent {\bf Theorem.} (Thm. 4.1.1 of [S1], but due to [GDH]). {\it  Let $S$ be a sphere with $n$ marked points, and let $\iota\in\Gamma_{0,[n]}$ be an involution whose two fixed points are marked. Let $T=S/\langle\iota\rangle$, equipped with the images of the marked points of $S$. Then:

(i) The fixed locus $\T(S)^\iota$ of $\iota$ in the Teichm\"uller space $\T(S)$ is isomorphic to $\T(T)$. In particular, it is nonempty and contractible.

(ii) The subgroup of $\Gamma_{0,[n]}$ preserving $\T(S)^\iota$ globally is precisely the centralizer of $\iota$.}

\vskip .2cm
It is shown in [S1] that $\varphi=\sigma_1\sigma_2\sigma_1
\sigma_3\sigma_2\sigma_1
\sigma_4\sigma_3\sigma_2\sigma_1$ is an involution in $\Gamma_{0,[6]}$ with
permutation $(15)(24)$. Conjugating it by the element 
$g=\sigma_2\sigma_3\sigma_4\sigma_3\in \Gamma_{0,[6]}$ with permutation $(235)$
yields an involution $g\varphi g^{-1}$ in $\Gamma_{0,[6]}$ with permutation
$(12)(34)$. 
By Theorem 3.5.1(i) of [S1], the fixed locus of $(12)(34)$ in 
$M_{0,6}$ is connected. By lifting paths in this locus to 
Teichm\"uller space, it follows that any two involutions in $\Gamma_{0,[6]}$
with the same permutation $(12)(34)$ are conjugate by an element
of $\Gamma_{0,6}$. 

Let $\iota\in\Gamma_{0,[6]}$ be an involution with permutation $(12)(34)$, hence conjugate to $g\varphi g^{-1}$.
Let us examine the
special locus in $M_{0,6}$ of the conjugacy class of this involution.
By Theorem 3.5.1 of [S1], the special
locus on $M_{0,6}$ of points with involution $\iota$ is a connected,
unramified double cover of the moduli space of the surface obtained by 
quotienting the 6-pointed sphere by the action of $\iota$, which is a 
4-pointed sphere. There is also a natural map from this special locus to 
$M_{0,4}$, obtained by forgetting the two fixed points of $\iota$.
The action of $\iota$ on $M_{0,6}$ sends the point $(0,1,\infty,t,a,b)$ 
to $(0,1,\infty,t,\iota_t(a),\iota_t(b))$, where $\iota_t(z)=(tz-t)/(z-t)$ 
is the M\"obius transformation exchanging $0$ and $1$ and exchanging 
$\infty$ and $t$. We can thus compute the associated special locus 
in $M_{0,6}$ by determining the fixed points of $\iota_t$.
The two fixed
points $a,b$ of this M\"obius transformation satisfy $(tz-t)/(z-t)=z$, 
i.e.~$z^2-2tz+t=0$, so $a+b=2t$ and $ab=t$. The special locus of $\iota$
is a connected unramified double cover of $M_{0,4}$, where the
two points $(0,1,\infty,t,a,b)$ and $(0,1,\infty,t,b,a)$ 
lie above $(0,1,\infty,t)\in M_{0,4}$. (Note that we cannot
have $a=b$, otherwise $a+b=2a=2t$ so $a=t$, but $ab=a^2=t$, so $t=0,1$ or
$\infty$ which is not a point of $M_{0,4}$.) 
Thus by taking the unordered pair $\{a,b\}$, we obtain a natural morphism
$$\eqalign{
\psi:M_{0,4}&\rightarrow M_{0,4+[2]}\cr
(0,1,\infty,t)&\mapsto (0,1,\infty,t,\{a,b\}),
}$$
sending $M_{0,4}$ isomorphically to the special locus of $\iota$ on 
$M_{0,4+[2]}$.

\vskip .1cm
Now, consider the forgetful map
$$\eqalign{
\rho:M_{0,4+[2]}&\rightarrow M_{0,2+[2]}\cr
(0,1,\infty,t,\{a,b\})&\mapsto (0,\infty,\{a,b\}).
}$$

\vskip .22cm
The moduli space $M_{0,2+[2]}$ is an orbifold $\P^1$ with
two points removed, corresponding to the pairs
$(0,\infty,\{1,1\})$ and $(0,\infty,\{1,0\})$, and an orbifold point
of order 2 at $(0,\infty,\{1,-1\})$, fixed under the exchange of 
$a$ and $b$. 
An explicit isomorphism from $M_{0,2+[2]}$ to $\P^1-\{0^2;1,\infty\}$
is given by
$$\eqalign{
w:M_{0,2+[2]}&\rightarrow \P^1-\{0^2;1,\infty\}\cr
(0,\infty,\{a,b\})&\mapsto {{(a+b)^2}\over{4ab}};
}$$
indeed, $w$ maps the ``points at infinity'' of $M_{0,2+[2]}$ to
$w(1,0)=\infty$ and $w(1,1)=1$, while the orbifold point on $M_{0,2+[2]}$
gives $w(1,-1)=0$. Write $\Psi=w\circ\rho\circ\psi$, so we have
$$\eqalign{
\Psi:M_{0,4}&\rightarrow \P^1-\{0^2;1,\infty\},\cr
(0,1,\infty,t)&\mapsto t.
}$$
Observing that the profinite orbifold fundamental group of $\P^1-\{0^2;1,\infty\}$
is isomorphic to $\hat R$, this gives an associated homomorphism
$$\Psi_*:\hat\Gamma_{0,4}\rightarrow\hat R.$$
Identifying $x$ and $y$ with loops (from a chosen base point, say $2$)
around $1$ and $\infty$, we have $\Psi_*(x)=d$, $\Psi_*(y)=e$, since
near $t=1$ the points $a,b$  undergo a half twist, whereas near 
$t=\infty$, we obtain a full twist of $0,b$ after rescaling by $a$.
Thus $\Psi_*$ is equal to the homomorphism $\phi$ of (II.3).

By part (ii) of the above theorem, the stabilizer in $\Gamma_{0,4+[2]}$ of the 
special locus $\T_{0,6}^\iota$ of $\iota$ in the 
Teichm\"uller space $\T_{0,6}$
is $\Cent_{\Gamma_{0,4+[2]}}(\iota)$. 
Thus two points of $\T_{0,6}^{\iota}$ lying over the same 
point of the special locus of $\iota$ in $M_{0,4+[2]}$ differ by an element 
of this centralizer. 
Indeed, if $P,gP\in\T_{0,6}^{\iota}$ for some $g\in\Gamma_{0,4+[2]}$, then $\iota$ and $g\iota g^{-1}$ are lifts of the same automorphism of $M_{0,4+[2]}$ fixing the same point $gP$. By uniqueness of lifts, 
they must coincide, so $g$ commutes with $\iota$. Thus
$$\psi(M_{0,4})\simeq
\T_{0,6}^{\iota}/
\Cent_{\Gamma_{0,4+[2]}}(\iota).  $$
Since $\T_{0,6}^{\iota}$ is contractible
by part (i), taking fundamental groups yields
$$\Cent_{\Gamma_{0,4+[2]}}(\iota)
=\psi_*(\Gamma_{0,4}),\eqno({\rm II.12})$$
where the right-hand group is the subgroup of $\pi_1(M_{0,4+[2]})$
given by the inclusion of the fundamental group of the special locus
$\psi(M_{0,4})\subset M_{0,4+[2]}$.

Now we pass to the profinite groups. Let $(\lambda,f)\in \widehat{GT}$ and
let $F$ be the corresponding standard automorphism of $\hat\Gamma_{0,[6]}$.
Let $H$ be the subgroup of $\Gamma_{0,[6]}$ generated by $\Gamma_{0,4+[2]}$ and $\iota$. Being a finite-index subgroup of a genus-zero mapping class group, $H$ is residually finite, good and of finite virtual cohomological type (cf. 
[BZ, \S 6.1]), so the hypotheses of [BZ, Theorem A] are satisfied.
By applying [BZ, Theorem A(i)] to $H$, together with the discrete 
conjugacy result above,
we find that all involutions in 
$\widehat\Gamma_{0,[6]}$ with permutation $(12)(34)$ are conjugate under 
$\widehat\Gamma_{0,4+[2]}$. This shows that up to composing $F$ with
an inner automorphism by an element of $\hat H$ (thus in fact by an element
of $\hat\Gamma_{0,4+[2]}$, multiplying by $\iota$ if necessary), 
we obtain an automorphism $\tilde F$ of 
$\hat\Gamma_{0,[6]}$ which fixes $\iota$. Thus $\tilde F$ preserves
$\Cent_{\hat\Gamma_{0,[6]}}(\iota)$, and it also restricts to an
automorphism of the subgroup $\hat\Gamma_{0,4+[2]}$, so it preserves
$\Cent_{\hat\Gamma_{0,4+[2]}}(\iota)$.

Applying [BZ, Theorem A(iii)] to $H$ and intersecting with 
$\widehat\Gamma_{0,4+[2]}$, we obtain
$$\Cent_{\widehat\Gamma_{0,4+[2]}}(\iota)
=\overline{\Cent_{\Gamma_{0,4+[2]}}(\iota)}
=\overline{\psi_*(\Gamma_{0,4})}
=\psi_*(\widehat\Gamma_{0,4}),$$
where the second equality follows from (II.12) and the last from density and compactness. Consequently, $\widetilde F$ preserves
$$  \Cent_{\widehat\Gamma_{0,4+[2]}}(\iota)
  =\psi_*(\widehat\Gamma_{0,4}).$$

Let $\pi:M_{0,4+[2]}\rightarrow M_{0,4}$ be the forgetful map defined by
forgetting the
unordered pair of points, so $\pi_*:\hat\Gamma_{0,4+[2]}\rightarrow \hat\Gamma_{0,4}$ and $\pi_*\circ \psi_*={\rm id}$.

Since $\widetilde F$ preserves the image of $\psi_*$, and $\pi_*\circ\psi_*=\id$, we have
$$
\widetilde F\circ\psi_*
=\psi_*\circ\pi_*\circ\widetilde F\circ\psi_*.
$$

Using the compatibility of the standard $\widehat{GT}$-action with the two forgetful maps $\pi$ and $\rho$, we obtain
$$F'_R\circ\Psi_{*}
\equiv w_{*}\circ\rho_{*}\circ\widetilde F\circ\psi_{*}
=\Psi_{*}\circ\pi_{*}\circ\widetilde F\circ\psi_{*}
\equiv\Psi_{*}\circ F
=F_R\circ\Psi_{*}.$$
Here $\equiv$ denotes equality up to inner automorphism, and the last equality follows from the definition of $F_R$, since $\Psi_*=\phi$. Since $\Psi_*$ is surjective, it follows that $F'_R=F_R$ in $\Out(\widehat R)$, concluding the proof of Lemma II.2, and thus of
Theorem II.1.\hfill{$\square$}
\vfill\eject
\ \vskip .5cm
\centerline{\titlefont III.  The pentagon relation implies the hexagon relation in \bigGThat}
\vskip .5cm
{\narrower{\narrower{\noindent In [F] (2010), H.~Furusho proved that the pentagon
relation implies the hexagon relation in the pro-unipotent
case, and raised the question of the profinite analogue
in a slightly different form (Question 14). On 24 December
2026, the author asked ChatGPT whether it could prove
that the pentagon relation implies the hexagon relation
in the profinite case. The essentials of the proof given here 
were obtained in response to this question, and considerably clarified
by subsequent animated discussions. }\par}\par}
\vskip .5cm
\noindent{\bf \S 1. The hexagon on involutions comes for free}

\smallskip
For any subset $S$ of a profinite group, we let $\langle S\rangle$
denote the closure of the subgroup generated by $S$.

Let $\widehat F_2$ be the free profinite group on two generators
$x,y$, and let $\iota$ be the involutive automorphism of
$\widehat F_2$ defined by
$$\iota(x)=x^{-1},\qquad \iota(y)=y^{-1}.$$
We consider the semidirect product
$$G=\widehat F_2\rtimes\langle\iota\rangle$$
and set
$$X=\iota,\qquad Y=\iota x,\qquad Z=\iota y.$$
Then $X,Y,Z$ are all involutions in $G$, and we have
$$XY=x,\qquad XZ=y.$$

Observe that $G$ is the free profinite product of the three
groups of order two generated by $X,Y,Z$ respectively.
Indeed, given any three involutions $I,J,K$ in a profinite
group, the assignments
$$\iota\mapsto I,\qquad x\mapsto IJ,\qquad y\mapsto IK$$
define a continuous homomorphism from $G$ to this group,
since conjugation by $I$ inverts both $IJ$ and $IK$.
This is clearly the unique such homomorphism sending
$X,Y,Z$ to $I,J,K$ respectively.

In particular, the subgroup
$$D=\langle X,Y\rangle=\langle x\rangle\rtimes\langle X\rangle$$
is the profinite dihedral group, with
$\langle x\rangle\simeq\widehat{\Bbb Z}$ and $XxX=x^{-1}$.
The same holds for the subgroups $\langle X,Z\rangle$
and $\langle Y,Z\rangle$.

\medskip
\noindent{\bf Theorem III.1.} {\it Let $f\in\widehat F_2'$
satisfy the pentagon relation (III) (and recall that by removing
a strand, (III) implies the symmetry relation (I)).
Since $f(X,Y)\in D'=\langle x^2\rangle$, we may define
$m\in\widehat{\Bbb Z}$ and $\lambda$ by
$$f(X,Y)=x^m,\qquad \lambda=1+2m.$$
Then $\lambda\in\widehat{\Bbb Z}^{\times}$, and for
$z=(xy)^{-1}$ we have
$$f(x,y)x^m f(z,x)z^m f(y,z)y^m=1
\qquad\hbox{in }\widehat F_2.\eqno({\rm III.1})$$
In particular, if $f(X,Y)=1$, the pentagon gives
$f(x,y)f(z,x)f(y,z)=1$.}

\medskip
\noindent{\bf Lemma III.2.} Assume only that
$f\in\widehat F_2'$ satisfies (I).
Define $m\in\widehat{\Bbb Z}$ by $f(X,Y)=x^m$.
For any two involutions $a,b$ in $G$, put $d=(ab)^{-1}$.
Then
$$f(a,b)a^m f(d,a)d^m f(b,d)b^m=1.\eqno({\rm III.2})$$

\smallskip
\noindent{\bf Proof.} Since $a(ab)a=(ab)^{-1}$, the
assignments $X\mapsto a$, $x\mapsto ab$ define a continuous
homomorphism from $D$ to $G$ sending $Y=Xx$ to $b$.
It therefore suffices to prove (III.2) for
$a=X$, $b=Y$, $d=x^{-1}$.

As $f\in\widehat F_2'$ and $D'=\langle x^2\rangle$,
$m$ is even and $t=f(X,x^{-1})$ belongs to
$\langle x^2\rangle$. The automorphism of $D$ fixing $x$
and sending $X$ to $Y=Xx$ fixes $t$, so
$f(Y,x^{-1})=t$. By (I), $f(x^{-1},X)=t^{-1}$.
Since $X^m=Y^m=1$, the left side of (III.2) is
$x^m t^{-1}x^{-m}t=1$.\hfill$\square$

\medskip
\noindent{\bf Corollary.} {\it Let $f\in\widehat F_2'$
satisfy relation (I), and let $m$ be as in Lemma III.2.
Then the hexagon relation holds for any pair of elements
$a,b$ of $G$ such that two of the three elements
$a,b,d=(ab)^{-1}$ are involutions. In particular, the
hexagon relation holds for every pair of elements of the
profinite dihedral group $D$.}

\smallskip
\noindent{\it Proof.} The first assertion follows immediately
from Lemma III.2, since the hexagon relation
$f(a,b)a^m$ $f(d,a)d^m f(b,d)b^m=1$ is invariant under
cyclic permutation of $a,b,d$. The second follows from
the first, since two rotations commute, two reflections
are involutions and the product of a rotation and a
reflection is a reflection.\hfill$\square$

\medskip
For arbitrary $a,b$ in a profinite group, put $d=(ab)^{-1}$
and write
$$L(a,b)=f(a,d),\qquad F(a,b)=f(a,b),\qquad R(a,b)=f(d,b).$$
Let ${\cal E}(a,b)$ denote the assertion that the hexagon
relation holds for the pair $(a,b)$. By (I), this is
equivalent to
$$b^m F(a,b)a^m=R(a,b)(ab)^m L(a,b).\eqno({\rm III.3})$$
This holds for commuting pairs. For involutions $i,j$ in
$G$ the lemma and its proof give
$${\cal E}(i,j),\qquad F(i,j)=(ij)^m,\qquad
L(i,j)\in\langle ij\rangle,\qquad
R(i,j)=L(i,j)^{-1}.\eqno({\rm III.4})$$

In particular, we have ${\cal E}(X,Z)$ by Lemma III.2
and ${\cal E}(x,Y)$ by the corollary, since $xY=X$.
Observe also that by (III.4)
$$L(x,Y)=f(x,X)=R(Y,X)\in\langle x\rangle,\qquad
L(X,Z)\in\langle y\rangle.$$

\medskip
\noindent{\bf The case $\lambda=1$.} If $f(X,Y)=1$,
then $m=0$ and ${\cal E}(a,b)$ reads
$F(a,b)=R(a,b)L(a,b)$.
\vskip .5cm
\noindent {\bf \S 2. The four key identities from the pentagon}
\vskip .2cm
Let $B_n$ denote the Artin braid group on $n$ strands generated by $\sigma_1,\ldots,
\sigma_{n-1}$ subject to the usual braid relations. Let $K_n$ denote the pure subgroup,
generated by braid $x_{ij}=\sigma_{j-1}\cdots \sigma_{i+1}\sigma_i^2\sigma_{i+1}^{-1}\cdots \sigma_{j-1}^{-1}$
for $1\le i<j\le n$.
Let $(\lambda,f)$ be a couple such that $f$ satisfies the pentagon relation (III). We
write the pentagon in its original
form (cf.~[D]) in the profinite completion $\hat{K}_4$ of $K_4$:
$$f(x_{23},x_{34})f(x_{1,23},x_{23,4})f(x_{12},x_{23})=
f(x_{12},x_{2,34})f(x_{12,3},x_{34})\eqno({\rm III.5})$$
where $x_{12,3}:=x_{13}x_{23}$ resp.~$x_{1,23}:=x_{12}x_{13}$ 
are braids like the double crossing $x_{12}$ with the first resp.~second
strand is doubled, and $x_{23,4}=x_{24}x_{34}$ resp.~$x_{2,34}:=x_{23}x_{24}$ are 
like the braid $x_{23}$ with the first resp.~second strand doubled. 

We now define an action of $B_n$ on $(G\times G)^n$, where
$G$ is the profinite group introduced in \S 1 (although the
construction works for any profinite group).  In the $n$-tuple
$((a_1,u_1),\ldots,(a_n,u_n))$, $\sigma_i$ modifies only the pairs
$(a_i,u_i),(a_{i+1},u_{i+1})$, sending them to
$$\sigma_i:\bigl(\cdots,(a_i,u_i),(a_{i+1},u_{i+1}),\cdots\bigr)
=\bigl(\cdots,(a_ia_{i+1}a_i^{-1},a_iu_{i+1}),(a_i,u_i),\cdots\bigr).\eqno({\rm III.6})$$
Observe that this action is compatible with passage to
quotients of $G$. For every open normal subgroup $U$ of $G$,
the action of $B_n$ on the finite set $(G/U\times G/U)^n$
extends continuously to $\widehat B_n$. Passing to the
inverse limit over all such $U$, we obtain a continuous action
of $\widehat B_n$ on $(G\times G)^n$.
\vskip .2cm
\noindent {\bf Remark.} Observe that since $(a_ia_{i+1}a_i^{-1})a_i=a_ia_{i+1}$,
the action of every braid preserves the product
$a_1\cdots a_n$ of the $a$-components.
\vskip .3cm
\noindent {\bf Goal of this section:} We want to compute the action of the two sides
of the pentagon (III.5) acting on quadruplets
$$((a_1,u_1),(a_2,u_2),(a_3,u_3),(a_4,u_4)),$$
more particularly the image of $u_i$ when $a_i=1$, for $i=1,2,3,4$. We do this in four
steps: 
\vskip .2cm
\noindent {\bf Step 1:} we first compute the action of $f(x_{12},x_{23})$ on triplets
in $(G\times G)^3$ (cf.~(III.14)),
\vskip .2cm
\noindent {\bf Step 2:} we develop the strand-doubling machinery which allows us to
compute the action of the three strand-doubled terms in (III.5) on quadruplets in 
$(G\times G)^4$ (cf.~(III.16)).
\vskip .2cm
\noindent {\bf Step 3:} we compute the action of the two remaining terms in (III.5) on
quadruplets (cf.~(III.17),(III.18)),
\vskip .2cm
\noindent {\bf Step 4:} by comparing the left- and right-hand sides of the pentagon
(III.5) acting on $u_i$ in quadruplets where $a_i=1$, for $i=1,2,3,4$, we determine the
four key identities (cf.~(KEY 1), (KEY 2), (KEY 3), (KEY 4)) on elements
$f\in\F'_2$ satisfying the pentagon.
\vskip .2cm
The four key identities will be used in \S 3 to prove the main theorem, deducing the
hexagon relation from the pentagon.
\vskip .3cm
\noindent {\bf \S 2.1. Step 1: the case $n=3$: determine the action of $f(x_{12},x_{23})$ on $u_i$ 
when $a_i=1$ for $i=1,2,3$.}
Let us compute the action of $x_{12}$, $x_{23}$
appearing in (III.5) on the tuple $((a_1,u_1),(a_2,u_2),(a_3,u_3))$.
\vskip .2cm
$$\eqalign{x_{12}:((a_1,u_1),(a_2,u_2),(a_3,u_3))&\buildrel{\sigma_1}\over\mapsto
((a_1a_2a_1^{-1},a_1u_2),(a_1,u_1),(a_3,u_3))\cr
&\buildrel{\sigma_1}\over\mapsto 
((a_1a_2a_1a_2^{-1}a_1^{-1},a_1a_2a_1^{-1}u_1),(a_1a_2a_1^{-1},a_1u_2),(a_3,u_3)).}\eqno({\rm III.7})$$
$$\eqalign{x_{23}:((a_1,u_1),(a_2,u_2),(a_3,u_3))&\buildrel{\sigma_2}\over\mapsto
((a_1,u_1),(a_2a_3a_2^{-1},a_2u_3),(a_2,u_2))\cr
&\buildrel{\sigma_2}\over\mapsto
((a_1,u_1),(a_2a_3a_2a_3^{-1}a_2^{-1},a_2a_3a_2^{-1}u_2),(a_2a_3a_2^{-1},a_2u_3)).}\eqno({\rm III.8})$$
Observe that setting $P_1=a_1a_2a_1^{-1}$, $P_2=a_1$, $P_3=a_2a_3a_2^{-1}$, $P_4=a_2$, we can
rewrite these actions as
$$\eqalign{((a_1,u_1),(a_2,u_2),(a_3,u_3))&\buildrel{x_{12}}\over\mapsto
((P_1a_1P_1^{-1},P_1u_1),(P_2a_2P_2^{-1},P_2u_2),(a_3,u_3))\cr
((a_1,u_1),(a_2,u_2),(a_3,u_3))&\buildrel{x_{23}}\over\mapsto
((a_1,u_1),(P_3a_2P_3^{-1},P_3u_2),(P_4a_3P_4^{-1},P_4u_3)),}\eqno({\rm III.9})$$
which makes it easy to write the actions of the inverses also:
$$\eqalign{((a_1,u_1),(a_2,u_2),(a_3,u_3))&\buildrel{x_{12}^{-1}}\over\mapsto
((Q_1^{-1}a_1Q_1,Q_1^{-1}u_1),(Q_2^{-1}a_2Q_2,Q_2^{-1}u_2),(a_3,u_3))\cr
((a_1,u_1),(a_2,u_2),(a_3,u_3))&\buildrel{x_{23}^{-1}}\over\mapsto
((a_1,u_1),(Q_3^{-1}a_2Q_3,Q_3^{-1}u_2),(Q_4^{-1}a_3Q_4,Q_4^{-1}u_3)),}\eqno({\rm III.10})$$
where $Q_1=a_2$, $Q_2=a_2^{-1}a_1a_2$, $Q_3=a_3$, $Q_4=a_3^{-1}a_2a_3$.
Let us give these actions explicitly in the special cases where $a_1,a_2$ or $a_3=1$:
$$\eqalign{&((1,u_1),(a_2,u_2),(a_3,u_3))\buildrel{x_{12}}\over\mapsto
((1,a_2u_1),(a_2,u_2),(a_3,u_3))\cr
&((1,u_1),(a_2,u_2),(a_3,u_3))\buildrel{x_{12}^{-1}}\over\mapsto
((1,a_2^{-1}u_1),(a_2,u_2),(a_3,u_3))\cr
&((1,u_1),(a_2,u_2),(a_3,u_3))\buildrel{x_{23}}\over\mapsto
((1,u_1),((a_2a_3a_2^{-1})a_2(a_2a_3a_2^{-1})^{-1},(a_2a_3a_2^{-1})u_2),(a_2a_3a_2^{-1},a_2u_3))\cr
&((1,u_1),(a_2,u_2),(a_3,u_3))\buildrel{x_{23}^{-1}}\over\mapsto
((1,u_1),(a_3^{-1}a_2a_3,a_3^{-1}u_2),(a_3^{-1}a_2^{-1}a_3a_2a_3,a_3^{-1}a_2^{-1}a_3u_3))\cr
&((a_1,u_1),(1,u_2),(a_3,u_3))\buildrel{x_{12}}\over\mapsto
((a_1,u_1),(1,a_1u_2),(a_3,u_3))\cr
&((a_1,u_1),(1,u_2),(a_3,u_3))\buildrel{x_{12}^{-1}}\over\mapsto
((a_1,u_1),(1,a_1^{-1}u_2),(a_3,u_3))\cr
&((a_1,u_1),(1,u_2),(a_3,u_3))\buildrel{x_{23}}\over\mapsto
((a_1,u_1),(1,a_3u_2),(a_3,u_3))\cr
&((a_1,u_1),(1,u_2),(a_3,u_3))\buildrel{x_{23}^{-1}}\over\mapsto
((a_1,u_1),(1,a_3^{-1}u_2),(a_3,u_3))\cr
&((a_1,u_1),(a_2,u_2),(1,u_3))\buildrel{x_{12}}\over\mapsto
(((a_1a_2a_1^{-1})a_1(a_1a_2a_1^{-1})^{-1},(a_1a_2a_1^{-1})u_1),(a_1a_2a_1^{-1},a_1u_2),(1,u_3))\cr
&((a_1,u_1),(a_2,u_2),(1,u_3))\buildrel{x_{12}^{-1}}\over\mapsto
((a_2^{-1}a_1a_2,a_2^{-1}u_1),((a_2^{-1}a_1a_2)^{-1}a_2(a_2^{-1}a_1a_2),(a_2^{-1}a_1a_2)^{-1}u_2),(1,u_3))\cr
&((a_1,u_1),(a_2,u_2),(1,u_3))\buildrel{x_{23}}\over\mapsto
((a_1,u_1),(a_2,u_2),(1,a_2u_3))\cr
&((a_1,u_1),(a_2,u_2),(1,u_3))\buildrel{x_{23}^{-1}}\over\mapsto
((a_1,u_1),(a_2,u_2),(1,a_2^{-1}u_3)).}\eqno({\rm III.11})$$
We now show how to use these to compute the action of any word, then any profinite
word in $x_{12}$, $x_{23}$ (and their inverses) on $u_i$ when $a_i=1$.
Let $W$ be any word in $x_{12}$ and $x_{23}$, and let $p$
and $q$ denote the total powers of $x_{23}$ and $x_{12}$
in $W$ respectively. Set $A=a_1a_2a_3$ and write
$$T_i(k)=(A^ka_iA^{-k},A^ka_i^{-k}u_i)$$
for $i=1,2,3$ and $k\in{\bf Z}$. Note that $T_i(0)=(a_i,u_i)$.

Observe that when $a_1=1$, the action of $W$ on the second
and third pairs $(a_2,u_2),(a_3,u_3)$ is simply that of $x_{23}^p$, since $x_{12}$
fixes both pairs. This action sends $(a_2,u_2)\mapsto T_2(p)$, $(a_3,u_3)\mapsto T_3(p)$,
as follows immediately by induction from (III.9) and (III.10).
Similarly, when $a_3=1$, the action of $W$ sends
$(a_1,u_1)\mapsto T_1(q)$, $(a_2,u_2)\mapsto T_2(q)$. Finally, when
$a_2=1$, both $x_{12}$ and $x_{23}$ fix $(a_1,u_1)$ and $(a_3,u_3)$.
We thus obtain
$$\cases{
W(x_{12},x_{23})((1,u_1),(a_2,u_2),(a_3,u_3))
=((1,A^pW(a_2,A^{-1})u_1),T_2(p),T_3(p))\cr
W(x_{12},x_{23})((a_1,u_1),(1,u_2),(a_3,u_3))
=((a_1,u_1),(1,W(a_1,a_3)u_2),(a_3,u_3))\cr
W(x_{12},x_{23})((a_1,u_1),(a_2,u_2),(1,u_3))
=(T_1(q),T_2(q),(1,A^qW(A^{-1},a_2)u_3)).
\cr
}\eqno({\rm III.12})$$
Since $F_2'$ is dense in $\widehat F_2'$ and $p=q=0$ for
every word $W\in F_2'$, observing that $T_i(0)=(a_i,u_i)$,
we obtain by continuity for every $f\in\widehat F_2'$
$$\cases{ f(x_{12},x_{23})((1,u_1),(a_2,u_2),(a_3,u_3))
=((1,f(a_2,(a_2a_3)^{-1})u_1),(a_2,u_2),(a_3,u_3))\cr
f(x_{12},x_{23})((a_1,u_1),(1,u_2),(a_3,u_3))
=((a_1,u_1),(1,f(a_1,a_3)u_2),(a_3,u_3))\cr
f(x_{12},x_{23})((a_1,u_1),(a_2,u_2),(1,u_3))
=((a_1,u_1),(a_2,u_2),(1,f((a_1a_2)^{-1},a_2)u_3)).  }\eqno({\rm III.13})$$
In particular, whenever one of the three $a$-components
is equal to $1$, all three $a$-components remain unchanged,
as do the two $u$-components attached to the other two strands.
\vskip .3cm
\noindent {\bf Definition of $g_1,g_2,g_3$.} By (III.9) and (III.10), given 
$f\in \F_2$ and a triplet $((a,v),(b,w),(c,t))\in (G\times G)^3$, there exist 
elements $g_i=g_i(a,b,c)$, depending on $f$, such that
$$f(x_{12},x_{23})\cdot((a,v),(b,w),(c,t))
=((g_1ag_1^{-1},g_1v),(g_2bg_2^{-1},g_2w),(g_3cg_3^{-1},g_3t)).\eqno({\rm III.14})$$
\vskip .3cm
\noindent {\bf \S 2.2. Step 2: move from $n=3$ to $n=4$ by strand doubling.}
\vskip .3cm
\noindent {\bf Definition of strand-doubling on triplets.} Consider triplets of elements
$((a,v),(b,w),(c,t))\in (G\times G)^3$. We obtain an element of $(G\times G)^4$
by {\it strand-doubling} as follows:
\vskip .2cm
\noindent $\bullet$ doubling the first strand means taking any quadruplet
$((a_1,u_1),(a_2,u_2),(a_3,u_3),(a_4,u_4))\in (G\times G)^4$ with 
$a_1a_2=a$, $a_3=b$, $a_4=c$, $u_1,u_2$ arbitrary, $u_3=w$, $u_4=t$,
\vskip .2cm
\noindent $\bullet$ doubling the second strand means taking any quadruplet
with $a_1=a$, $a_2a_3=b$, $a_4=c$, $u_1=v$, $u_2,u_3$ arbitrary, $u_4=t$,
\vskip .2cm
\noindent $\bullet$ doubling the third strand means taking any quadruplet
with $a_1=a$, $a_2=b$, $a_3a_4=c$, $u_1=v$, $u_2=w$, $u_3,u_4$ arbitrary.
\vskip .2cm
Note that by this definition, every quadruplet in $(G\times G)^4$ can be obtained
by doubling a strand of some triplet in $(G\times G)^3$.

Recall the elements $g_1,g_2,g_3$ from (III.14). We use the strand-doubling notation:
In the case $n=4$, we write for $i=1,2,3$:
$$\cases{g_i^{1,2,3}=g_i(a_1,a_2,a_3)\cr
g_i^{12,3,4}=g_i(a_1a_2,a_3,a_4)\cr
g_i^{1,23,4}=g_i(a_1,a_2a_3,a_4)\cr
g_i^{1,2,34}=g_i(a_1,a_2,a_3a_4)\cr
g_i^{2,3,4}=g_i(a_2,a_3,a_4).}\eqno({\rm III.15})$$
\vskip .3cm
\noindent{\bf Strand Doubling Lemma.} {\it Let $f\in\widehat F_2$, and define $g_i$ for 
$i=1,2,3$ as in (III.14).  Then the action of the braids with $i$-th strand doubled on 
a quadruplet obtained by doubling the $i$-th strand of $((a,v),(b,w),(c,t))$ is given as 
follows:
$$\cases{f(x_{12,3},x_{34})((a_1,u_1),(a_2,u_2),(b,w),(c,t))\cr
f(x_{1,23},x_{23,4})((a,v),(a_2,u_2),(a_3,u_3),(c,t))\cr
f(x_{12},x_{2,34})((a,v),(b,w),(a_3,u_3),(a_4,u_4))\cr}$$
are respectively equal to
$$\cases{((g_1^{12,3,4}a_1{g_1^{12,3,4}}^{-1},g_1^{12,3,4}u_1),
(g_1^{12,3,4}a_2{g_1^{12,3,4}}^{-1},g_1^{12,3,4}u_2),(g_2^{12,3,4}b{g_2^{12,3,4}}^{-1},
g_2^{12,3,4}w), (g_3^{12,3,4}c{g_3^{12,3,4}}^{-1},g_3^{12,3,4}t))\cr
((g_1^{1,23,4}a{g_1^{1,23,4}}^{-1},g_1^{1,23,4}v),(g_2^{1,23,4}a_2{g_2^{1,23,4}}^{-1},g_2^{1,23,4}u_2), (g_2^{1,23,4}a_3{g_2^{1,23,4}}^{-1},g_2^{1,23,4}u_3),(g_3^{1,23,4}c{g_3^{1,23,4}}^{-1},g_3^{1,23,4}t))\cr
((g_1^{1,2,34}a{g_1^{1,2,34}}^{-1},g_1^{1,2,34}v),(g_2^{1,2,34}b{g_2^{1,2,34}}^{-1},g_2^{1,2,34}w),(g_3^{1,2,34}a_3{g_3^{1,2,34}}^{-1},g_3^{1,2,34}u_3), (g_3^{1,2,34}a_4{g_3^{1,2,34}}^{-1},g_3^{1,2,34}u_4)).}\eqno({\rm III.16})$$}
\medskip
\noindent{\it Proof.}
It suffices to examine what happens when two consecutive
strands cross, one of them having been doubled.

Suppose first that the left-hand strand is doubled. By (III.6) we have
$$\eqalign{
((p,r),(q,s),(d,t))
&\buildrel\sigma_2\over\longmapsto
((p,r),(qdq^{-1},qt),(q,s))\cr
&\buildrel\sigma_1\over\longmapsto
((pqdq^{-1}p^{-1},pqt),(p,r),(q,s)).\cr
}$$
Thus the action on the pair $(d,t)$ is exactly the same as
if it had crossed a single strand with $a$-component $pq$, and the two
pairs forming the doubled strand are unchanged.

Suppose now that the right-hand strand is doubled. We have
$$\eqalign{
((d,t),(p,r),(q,s))
&\buildrel\sigma_1\over\longmapsto
((dpd^{-1},dr),(d,t),(q,s))\cr
&\buildrel\sigma_2\over\longmapsto
((dpd^{-1},dr),(dqd^{-1},ds),(d,t)).\cr
}$$
Thus $r$ and $s$ are both multiplied on the left by $d$,
and the product of the two new $a$-components is
$$dpd^{-1}dqd^{-1}=d(pq)d^{-1},$$
which is precisely the new $a$-component of the original undoubled
strand.

The same assertions hold for the inverse crossings, by
inverting the above bijections. Thus throughout the action
of any finite braid word, the product of the $a$-components of the
two strands forming the doubled strand is always equal to
the current $a$-component of the original strand, and the two 
$u$-components are multiplied on the left by exactly the same successive
elements as the $u$-component of the original strand.
The result follows for finite words, and hence by continuity
for profinite words.\hfill{$\square$}
\vskip .3cm
\noindent {\bf \S 2.3. Step 3. Action of $f(x_{12},x_{23})$ and $f(x_{23},x_{34})$ on $u_i$ when $a_i=1$.}
\vskip .2cm
Recall that the goal given at the beginning of \S 2 is to compute
the action of the two sides of the pentagon equation (III.5) on $u_i$ when $a_i=1$ for
$i=1,2,3,4$, in order to obtain four key identities on $f$.
The actions of the three terms of (III.5) containing doubled strands 
are given in (III.16). The actions of the remaining two terms $f(x_{12},x_{23})$
and $f(x_{23},x_{34})$ on arbitrary quadruplets in $(G\times G)^4$ come directly 
from (III.14) by adding an untouched fourth or first pair respectively:
\vskip .3cm
$$\cases{f(x_{12},x_{23})((a_1,u_1),(a_2,u_2),(a_3,u_3),(a_4,u_4))\cr
f(x_{23},x_{34})((a_1,u_1),(a_2,u_2),(a_3,u_3),(a_4,u_4))}$$
are respectively equal to
$$\cases{((g_1^{1,2,3}a_1{g_1^{1,2,3}}^{-1},g_1^{1,2,3}u_1),
(g_2^{1,2,3}a_2{g_2^{1,2,3}}^{-1},g_2^{1,2,3}u_2),
(g_3^{1,2,3}a_3{g_3^{1,2,3}}^{-1},g_3^{1,2,3}u_3),(a_4,u_4))\ \ \ \ \ \ (III.17)\cr
((a_1,u_1),(g_1^{2,3,4}a_2{g_1^{2,3,4}}^{-1},g_1^{2,3,4}u_2),
(g_2^{2,3,4}a_3{g_2^{2,3,4}}^{-1},g_2^{2,3,4}u_3),
(g_3^{2,3,4}a_4{g_3^{2,3,4}}^{-1},g_3^{2,3,4}u_4)).\ \ \ \ \ \,(III.18)}$$
\vskip .3cm
\noindent {\bf \S 2.4. Step 4. The four key identities from the pentagon.}
\vskip .3cm
The four key identities obtained here by applying the left-hand side and the
right-hand side to $u_i$ in the case where $a_i=1$ for $i=1,2,3,4$ will be key
to proving the main theorem in \S 3.
Writing $g_i=g_i^{1,2,3}=g_i(a_1,a_2,a_3)$ and applying (III.13) yields some information
about the $g_i$ in terms of $f$ which will be useful in our calculations of these 
identities:
$$\cases{
g_1(1,a_2,a_3)=f(a_2,(a_2a_3)^{-1}),\quad
g_2(1,a_2,a_3)=g_3(1,a_2,a_3)=1\cr
g_2(a_1,1,a_3)=f(a_1,a_3),\quad
g_1(a_1,1,a_3)=g_3(a_1,1,a_3)=1\cr
g_3(a_1,a_2,1)=f((a_1a_2)^{-1},a_2),\quad
g_1(a_1,a_2,1)=g_2(a_1,a_2,1)=1.  }\eqno({\rm III.19})$$
\vskip .3cm
\noindent {\bf Case 1. Applying the pentagon to $u_1$ when $a_1=1$.}
We now apply the two sides of the pentagon relation (III.5) to a quadruplet
$((1,u_1),(a_2,u_2),(a_3,u_3),(a_4,u_4))$. 
\vskip .3cm
\noindent {\bf Right-hand side $f(x_{12},x_{2,34})f(x_{12,3},x_{34})$.} 
Let 
$$((1,u''_1),(a''_2,u''_2),(a''_3,u''_3),(a''_4,u''_4))=
f(x_{12},x_{2,34})((1,u'_1),(a'_2,u'_2),(a'_3,u'_3),(a'_4,u'_4))$$
where
$$((1,u'_1),(a'_2,u'_2),(a'_3,u'_3),(a'_4,u'_4))=
f(x_{12,3},x_{34})((1,u_1),(a_2,u_2),(a_3,u_3),(a_4,u_4)).$$
Then by the last and first lines of (III.16), and taking into account that
$a_1=a'_1=1$,  we have
$$u''_1=g_1(1,a'_2,a'_3a'_4)u'_1,\ \ \ u'_1=g_1(a_2,a_3,a_4)u_1,$$
so we can write
$$f(x_{12},x_{2,34})f(x_{12,3},x_{34})(u_1)=g_1(1,a'_2,a'_3a'_4)g_1(a_2,a_3,a_4)u_1,$$
or, by (III.19),
$$f(x_{12},x_{2,34})f(x_{12,3},x_{34})(u_1)=f(a'_2,(a'_2a'_3a'_4)^{-1})g_1(a_2,a_3,a_4)u_1.$$
Now, the remark just following (III.6) shows that the image of the product $a_1a_2a_3a_4$ is
preserved by the entire action of $\hat{B}_4$ on $(G\times G)^4$, so here in particular
where we have $a_1=1$, we have $a'_2a'_3a'_4=a_2a_3a_4$. Furthermore, by the first
line of (III.16) we have
$$a'_2=g_1^{12,3,4}a_2{g_1^{12,3,4}}^{-1}=g_1(a_2,a_3,a_4)a_2g_1(a_2,a_3,a_4)^{-1},$$
so we find
$$f(x_{12},x_{2,34})f(x_{12,3},x_{34})(u_1)=
f(g_1^{2,3,4}a_2{g_1^{2,3,4}}^{-1},(a_2a_3a_4)^{-1})g_1^{2,3,4}u_1.\eqno({\rm III.20})$$

\noindent {\bf Left-hand side.} Here we set
$$((1,u'''_1),(a'''_2,u'''_2),(a'''_3,u'''_3),(a'''_4,u'''_4))=f(x_{23},x_{34})
((1,u''_1),(a''_2,u''_2),(a''_3,u''_3),(a''_4,u''_4))$$
where
$$((1,u''_1),(a''_2,u''_2),(a''_3,u''_3),(a''_4,u''_4))=f(x_{1,23},x_{23,4})
((1,u'_1),(a'_2,u'_2),(a'_3,u'_3),(a'_4,u'_4))$$
where
$$((1,u'_1),(a'_2,u'_2),(a'_3,u'_3),(a'_4,u'_4))=f(x_{12},x_{23})
((1,u_1),(a_2,u_2),(a_3,u_3),(a_4,u_4)).$$
Then by (III.18) we have
$$u'''_1=u''_1,$$
by (III.16) we have
$$u''_1=g_1(1,a'_2a'_3,a'_4)u'_1,$$
and by (III.17) we have
$$u'_1=g_1(1,a_2,a_3)u_1=f(a_2,(a_2a_3)^{-1})u_1,$$
as well as
$$\cases{a'_2=g_2(1,a_2,a_3)a_2g_2(1,a_2,a_3)^{-1}=a_2\cr
a'_3=g_3(1,a_2,a_3)a_3g_3(1,a_2,a_3)^{-1}=a_3\cr
a'_4=a_4.}$$
So in total we find that the desired quantity $u'''_1$ is given by
$$f(x_{23},x_{34})f(x_{1,23},x_{23,4})f(x_{12},x_{23})(u_1)=
f(a_2a_3,(a_2a_3a_4)^{-1})f(a_2,(a_2a_3)^{-1})u_1\eqno({\rm III.21})$$
Equating the effects of the two sides of (III.5) on $u_1$ in the case $a_1=1$ means
that (III.20)=(III.21), so we have
$$f(a_2a_3,(a_2a_3a_4)^{-1})f(a_2,(a_2a_3)^{-1})
=f(g_1^{2,3,4}a_2{g_1^{2,3,4}}^{-1},(a_2a_3a_4)^{-1})g_1^{2,3,4}.\eqno({\rm Key\ 1})$$
\vskip .1cm
\noindent {\bf Case 2. Applying the pentagon to $u_2$ when $a_2=1$.} 

\noindent {\bf Right-hand side.} We write
$$((a''_1,u''_1),(1,u''_2),(a''_3,u''_3),(a''_4,u''_4))=f(x_{12},x_{2,34})
((a'_1,u'_1),(1,u'_2),(a'_3,u'_3),(a'_4,u'_4))$$
where
$$((a'_1,u'_1),(1,u'_2),(a'_3,u'_3),(a'_4,u'_4))=f(x_{12,3},x_{34})
((a_1,u_1),(1,u_2),(a_3,u_3),(a_4,u_4)),$$
and from (III.16), we compute 
$$u''_2=f(x_{12},x_{2,34})f(x_{12,3},x_{34})(u_2)=g_2(a'_1,1,a'_3a'_4)u'_2=f(a'_1,a'_3a'_4)u'_2,\eqno({\rm III.22})$$
from (III.19), and
$$\cases{u'_2=g_1(a_1,a_3,a_4)u_2\cr
a'_1=g_1(a_1,a_3,a_4)a_1g_1(a_1,a_3,a_4)^{-1}\cr
a'_3=g_2(a_1,a_3,a_4)a_3g_2(a_1,a_3,a_4)^{-1}\cr
a'_4=g_3(a_1,a_3,a_4)a_4g_3(a_1,a_3,a_4)^{-1},}\eqno({\rm III.23})$$
so we finally obtain
$$f(x_{12},x_{2,34})f(x_{12,3},x_{34})(u_2)=f(a'_1,a'_3a'_4)g_1(a_1,a_3,a_4)u_2.\eqno({\rm III.24})$$
Instead of continuing on and expanding (III.24) in the variables $a_1,a_3,a_4$, 
let us now compute the other side.
\vskip .2cm
\noindent {\bf Left-hand side.} Set
$$((a'''_1,u'''_1),(1,u'''_2),(a'''_3,u'''_3),(a'''_4,u'''_4))=f(x_{23},x_{34})
((a'_1,u'_1),(1,u'_2),(a'_3,u'_3),(a'_4,u'_4))$$
where
$$((a'_1,u'_1),(1,u'_2),(a'_3,u'_3),(a'_4,u'_4))=f(x_{1,23},x_{23,4})
((a''_1,u''_1),(1,u''_2),(a''_3,u''_3),(a''_4,u''_4))$$
where
$$((a''_1,u''_1),(1,u''_2),(a''_3,u''_3),(a''_4,u''_4))=f(x_{12},x_{23})
((a_1,u_1),(1,u_2),(a_3,u_3),(a_4,u_4)).$$
(NB - we have inverted the use of primes and double primes for a good reason which will
become clear below.) Then by (III.18) we have
$$u'''_2=g_1(1,a'_3,a'_4)u'_2=f(a'_3,(a'_3a'_4)^{-1})u'_2$$
where by (III.16) we have
$$\cases{u'_2=g_2(a''_1,a''_3,a''_4)u''_2\cr
a'_1=g_1(a''_1,a''_3,a''_4)a''_1g_1(a''_1,a''_3,a''_4)^{-1}\cr
a'_3=g_2(a''_1,a''_3,a''_4)a''_3g_2(a''_1,a''_3,a''_4)^{-1}\cr
a'_4=g_3(a''_1,a''_3,a''_4)a''_4g_3(a''_1,a''_3,a''_4)^{-1},}\eqno({\rm III.25})$$
so we find 
$$\eqalign{u'''_2&=f(x_{23},x_{34})f(x_{1,23},x_{23,4})f(x_{12},x_{23})(u_2)\cr
&=g_1(1,a'_3,a'_4)u'_2\cr
&=f(a'_3,(a'_3a'_4)^{-1})u'_2\cr
&=f(a'_3,(a'_3a'_4)^{-1})g_2(a''_1,a''_3,a''_4)u''_2\cr
&=f(a'_3,(a'_3a'_4)^{-1})g_2(a''_1,a''_3,a''_4)f(a_1,a_3)u_2.}\eqno({\rm III.26})$$
But observe by (III.17) and (III.19) that we have
$$\cases{u''_2=g_2(a_1,1,a_3)u_2=f(a_1,a_3)u_2\cr
a''_1=g_1(a_1,1,a_3)a_1g_1(a_1,1,a_3)^{-1}=a_1\cr
a''_3=g_3(a_1,1,a_3)a_3g_3(a_1,1,a_3)^{-1}=a_3\cr
a''_4=a_4,}$$
so from (III.25), we have 
$$\cases{u'_2=g_2(a_1,a_3,a_4)f(a_1,a_3)u_2\cr
a'_1=g_1(a_1,a_3,a_4)a_1g_1(a_1,a_3,a_4)^{-1}\cr
a'_3=g_2(a_1,a_3,a_4)a_3g_2(a_1,a_3,a_4)^{-1}\cr
a'_4=g_3(a_1,a_3,a_4)a_4g_3(a_1,a_3,a_4)^{-1},}\eqno({\rm III.27})$$
and (III.26) then becomes
$$u'''_2=f(x_{23},x_{34})f(x_{1,23},x_{23,4})f(x_{12},x_{23})(u_2)
=f(a'_3,(a'_3a'_4)^{-1})g_2(a_1,a_3,a_4)f(a_1,a_3)u_2.\eqno({\rm III.28})$$
Comparing (III.27) and (III.23) we see that $a'_1,a'_3,a'_4$ from this left-hand side
calculation are equal to the $a'_1,a'_3,a'_4$ from the right-hand side calculation (this
convenient fact is why we inverted primes and double primes here). Thus we can compare
the result (III.24) of the right-hand side calculation directly with (III.28), leaving in the
variables $a'_1,a'_3,a'_4,a_1,a_3,a_4$ which have the same meaning in both, and we obtain
$$f(a'_3,(a'_3a'_4)^{-1})g_2(a_1,a_3,a_4)f(a_1,a_3)=f(a'_1,a'_3a'_4)g_1(a_1,a_3,a_4).\eqno({\rm Key\ 2})$$
\vskip .2cm
\noindent {\bf Cases 3 and 4: $u_3$ when $a_3=1$ and $u_4$ when $a_4=1$.} The 
calculations in these cases are analogous to those above, and we leave them to the reader.
The identities resulting from comparing the left and right sides of (III.5) acting on
$u_3$ resp.~$u_4$ are the following:
$$f(a'_2,a'_4)g_2(a_1,a_2,a_4)f((a_1a_2)^{-1},a_2)
=g_3(a_1,a_2,a_4)f(a_1a_2,a_4).
\eqno({\rm Key\ 3})$$
%
$$f((a'_2a'_3)^{-1},a'_3)f((a_1a_2a_3)^{-1},a'_2a'_3)
=g_3(a_1,a_2,a_3)f((a_1a_2a_3)^{-1},a_3).
\eqno({\rm Key\ 4})$$
\vskip .1cm
\noindent {\bf Notation.} Recall the notation introduced in \S 1,
$$L(a,b)=f(a,(ab)^{-1}),\qquad F(a,b)=f(a,b),\qquad
R(a,b)=f((ab)^{-1},b),$$
We introduce subscripts $1,2,3,4$ on $L,F,R$ and ${\cal E}$
corresponding respectively to the four pairs
$$(a_1,a_2),\qquad (a_1a_2,a_3),\qquad
(a'_2,a'_3),\qquad (a'_1,a'_2a'_3).$$
In each of the four key identities, let us now denote the
three remaining $a$-components, in their original order, by
$a_1,a_2,a_3$, renumbering the corresponding primed components
in the same way. With the notation introduced above, our four
key identities then take the particularly simple form
$$\eqalignno{
L_2L_1&=L_4g_1&({\rm KEY\ 1})\cr
L_3g_2F_1&=F_4g_1&({\rm KEY\ 2})\cr
F_3g_2R_1&=g_3F_2&({\rm KEY\ 3})\cr
R_3R_4&=g_3R_2.&({\rm KEY\ 4})\cr
}$$
\vskip .5cm
\noindent{\bf \S 3. Proof of the main theorem: pentagon implies hexagon}

\smallskip
We retain the notation of \S 1, so that
$$G=\widehat F_2\rtimes\langle\iota\rangle,\qquad
X=\iota,\qquad Y=\iota x,\qquad Z=\iota y,$$
where $X,Y,Z$ are involutions and $XY=x$, $XZ=y$.

Let $f\in\widehat F_2'$ satisfy the pentagon relation (III).
We now use the four key identities of \S 2 together with the
hexagons of \S 1 to deduce relation (II). The idea is simple.
In Lemma III.3 we show that, given an arbitrary triplet of
elements of $G$, the four key identities allow us to deduce
any one of four hexagons from the other three. We then
choose the triplet in such a way that three of the hexagons
hold by Lemma III.2 and its corollary, while the two arguments
$A,B$ of the fourth hexagon topologically generate $\widehat F_2$.

\medskip
\noindent{\bf With the four key identities, three hexagons
imply a fourth.}
Let $(a_1,a_2,a_3)$ be an arbitrary triplet of elements of $G$,
and as before, set
$$a_i'=g_i a_i g_i^{-1},\qquad
g_i=g_i(a_1,a_2,a_3),\qquad i=1,2,3,$$
where the $g_i$ are given by the action of $f(x_{12},x_{23})$
on triplets as in (III.14). By the remark after (III.6), we have
$$P:=a_1a_2a_3=a_1'a_2'a_3'.$$

Recall also that the action of $f(x_{12},x_{23})$ on the
$a$-components is independent of the $u$-components. Thus
the map
$$(a_1,a_2,a_3)\longmapsto(a_1',a_2',a_3')$$
is a bijection of $G^3$, its inverse being given by the action
of $f(x_{12},x_{23})^{-1}$ on the $a$-components.

Recall from (III.3) that ${\cal E}(a,b)$ denotes the assertion
that the hexagon holds for the pair $(a,b)$, i.e.
$$b^m F(a,b)a^m=R(a,b)(ab)^m L(a,b).$$
Using the same convention for subscripts as for $L,F,R$
at the end of \S 2, we write
$$\left\{\eqalign{
{\cal E}_1&={\cal E}(a_1,a_2)\cr
{\cal E}_2&={\cal E}(a_1a_2,a_3)\cr
{\cal E}_3&={\cal E}(a_2',a_3')\cr
{\cal E}_4&={\cal E}(a_1',a_2'a_3').\cr
}\right.$$

\medskip
\noindent{\bf Lemma III.3.} Any three of the four assertions
${\cal E}_1,{\cal E}_2,{\cal E}_3,{\cal E}_4$ imply the fourth.

\smallskip
\noindent{\bf Proof.} Suppose that
${\cal E}_1,{\cal E}_2,{\cal E}_3$ hold, i.e.
$$\left\{\eqalign{
a_2^m F_1 a_1^m&=R_1(a_1a_2)^m L_1\cr
a_3^m F_2(a_1a_2)^m&=R_2 P^m L_2\cr
(a_3')^m F_3(a_2')^m&=R_3(a_2'a_3')^m L_3.\cr
}\right.$$
We wish to prove ${\cal E}_4$, namely
$$(a_2'a_3')^m F_4(a_1')^m=R_4 P^m L_4.$$
Multiplying the desired identity on the left by $R_3$ and
on the right by $g_1$, and recalling throughout that
$(a_i')^m g_i=g_i a_i^m$, we compute
$$\eqalignno{
R_3(a_2'a_3')^m F_4(a_1')^m g_1
 &=R_3(a_2'a_3')^m L_3 g_2 F_1 a_1^m
   &\hbox{by (KEY 2)}\cr
 &=(a_3')^m F_3(a_2')^m g_2 F_1 a_1^m
   &\hbox{by ${\cal E}_3$}\cr
 &=(a_3')^m F_3 g_2 R_1(a_1a_2)^m L_1
   &\hbox{by ${\cal E}_1$}\cr
 &=g_3 a_3^m F_2(a_1a_2)^m L_1
   &\hbox{by (KEY 3)}\cr
 &=g_3 R_2 P^m L_2 L_1
   &\hbox{by ${\cal E}_2$}\cr
 &=R_3 R_4 P^m L_4 g_1
   &\hbox{by (KEY 4) and (KEY 1).}\cr
}$$
Cancelling $R_3$ on the left and $g_1$ on the right gives
precisely ${\cal E}_4$.

Since all the steps in this calculation are reversible, and
each of the four hexagon identities occurs exactly once, any
three of them imply the fourth.\hfill$\square$

\medskip
\noindent{\bf The choice of the triplet.}
Observe that in order for the first three hexagons to hold,
it suffices that $a_2,a_3$ and $a_1a_2$ be involutions.
Indeed, ${\cal E}_1$ then holds by the corollary to Lemma III.2,
since $a_2$ and $(a_1a_2)^{-1}$ are involutions, and
${\cal E}_2$ and ${\cal E}_3$ hold by Lemma III.2, since
$a_2',a_3'$ are conjugate to $a_2,a_3$ respectively.

Let us therefore take
$$(a_1,a_2,a_3)=(XY,Y,Z)=(x,Y,Z),$$
so that $a_1a_2=X$. Setting
$$g_i=g_i(x,Y,Z),\qquad i=1,2,3,$$
we have
$$a_1'=g_1 xg_1^{-1},\qquad
a_2'=g_2 Yg_2^{-1},\qquad a_3'=g_3 Zg_3^{-1}.$$
The four pairs of Lemma III.3 are thus
$$(x,Y),\qquad (X,Z),\qquad (a_2',a_3'),\qquad
(a_1',a_2'a_3').$$
The first three hexagons hold by the observation above.
Thus, setting
$$A=a_1',\qquad B=a_2'a_3',$$
we obtain ${\cal E}(A,B)$ by Lemma III.3. Moreover, by the
invariance of the product of the $a$-components, we have
$$AB=a_1'a_2'a_3'=a_1a_2a_3=XYYZ=XZ=y.$$
Thus we have shown the identity ${\cal E}(A,B)$, given by 
$$B^m f(A,B)A^m=f(y^{-1},B)y^m f(A,y^{-1}).\eqno({\rm III.29})$$
In order to prove that the pentagon implies the full hexagon relation (II),
it suffices to show that $A$,$B$ generate a free profinite group on
two generators. In fact, since $\widehat F_2$ is normal in $G$, we have
$A=g_1 xg_1^{-1}\in\widehat F_2$, and thus
$B=A^{-1}y\in\widehat F_2$ as well, so it suffices to show that 
$A,B$ topologically generate all of $\hat{F}_2$.

\medskip
\noindent{\bf Lemma III.4.} The elements $A,B$ topologically
generate $\widehat F_2$.

\smallskip
\noindent{\bf Proof.} Let $H=\langle A,B\rangle$. Clearly
$y=AB\in H$ and $L(A,B)\in H$. Recall the identity (KEY 1) given by
$$L_2 L_1=L_4 g_1,$$
which in our present situation specializes to
$$L(X,Z)L(x,Y)=L(A,B)g_1.$$
But we observed at the end of \S 1 that
$$L(X,Z)\in\langle y\rangle\subseteq H,\qquad
L(x,Y)\in\langle x\rangle.$$
Thus, setting $h=L(A,B)^{-1}L(X,Z)\in H$, we have
$g_1=hL(x,Y)$. Since $L(x,Y)$ commutes with $x$, we obtain
$$A=g_1 xg_1^{-1}=hxh^{-1},$$
so $x=h^{-1}Ah\in H$. Consequently
$$\langle A,B\rangle=\langle x,y\rangle=\widehat F_2,$$
completing the proof of the lemma.\hfill$\square$
\vskip .3cm
We have now shown that the pentagon relation (III) on $f\in \hat{F}'_2$ implies the
four key identities which in turn imply the full hexagon relation (III.1) for an element
$m\in \hat{Z}$. To complete the proof of Theorem III.1, it remains only to check that
$\lambda:=1+2m$ is a unit.
\vskip .6cm
\noindent{\bf \S 4. $\lambda$ is a unit}
\vskip .3cm
It remains to show that $\lambda=1+2m$ belongs to
$\widehat{\Bbb Z}^{\times}$. For this we will use only
(KEY 2) and the results of \S 1.

Recall from \S 3 that the map
$$(a_1,a_2,a_3)\longmapsto(a_1',a_2',a_3')$$
given by the action of $f(x_{12},x_{23})$ on the
$a$-components is a bijection of $G^3$. It restricts to
a bijection of $D^3$, since the actions of both
$f(x_{12},x_{23})$ and its inverse preserve $D^3$.

Let us choose the triplet $(a_1,a_2,a_3)\in D^3$ such that
$$(a_1',a_2',a_3')=(X,Y,Y).$$
Since $a_i'=g_i a_i g_i^{-1}$, the three elements
$a_1,a_2,a_3$ are involutions. Moreover, the elements
$g_i=g_i(a_1,a_2,a_3)$ all belong to $D$.

Recall the identity (KEY 2) given by
$$L_3 g_2 F_1=F_4 g_1.$$
With our choice of primed variables, we have
$$\eqalign{
L_3&=f(a_2',(a_2'a_3')^{-1})=f(Y,1)=1\cr
F_4&=f(a_1',a_2'a_3')=f(X,1)=1,\cr
}$$
since $f\in\widehat F_2'$. Moreover, since $a_1,a_2$
are involutions, we have by (III.4)
$$F_1=f(a_1,a_2)=(a_1a_2)^m.$$
Thus (KEY 2) reduces to
$$g_1=g_2(a_1a_2)^m.$$

Setting $t=a_1a_2$ and observing that $a_1ta_1=t^{-1}$,
we now compute
$$\eqalign{
x&=XY=a_1'a_2'\cr
 &=g_1a_1g_1^{-1}g_2a_2g_2^{-1}\cr
 &=g_2t^ma_1t^{-m}a_2g_2^{-1}\cr
 &=g_2t^{2m}a_1a_2g_2^{-1}\cr
 &=g_2t^{2m+1}g_2^{-1}\cr
 &=(g_2tg_2^{-1})^\lambda.\cr
}$$
But $t$, being the product of two involutions in $D$,
belongs to $\langle x\rangle$, and since $\langle x\rangle$
is normal in $D$, so does $g_2tg_2^{-1}$. Thus we may write
$$g_2tg_2^{-1}=x^k,\qquad k\in\widehat{\Bbb Z},$$
so that
$$x=x^{k\lambda}.$$
Since $\langle x\rangle\simeq\widehat{\Bbb Z}$, we obtain
$k\lambda=1$, so $\lambda\in\widehat{\Bbb Z}^{\times}$,
which completes the proof of Theorem III.1.\hfill${\square}$
\vfill\eject
\noindent {\bf References}
\vskip .4cm
\vskip .2cm\noindent
[AI1] GPT-6 Astra (ChatGPT Pro mode), Claude Fable 5.2 and Claude Opus 5.5, The 
profinite Grothendieck-Teichm\"uller monoid is a group, on a question of Lochak and 
Schneps, preprint 2026, hexagon:2611.01024v3.

\vskip .2cm\noindent
[AI2] GPT-6 Astra (ChatGPT Pro mode), Claude Fable 5.2 and Claude Opus 5.5, Relations 
(III$'$) and (IV) of Nakamura and Schneps hold on the profinite Grothendieck-Teichm\"uller group, with an application to the two elliptic points of the modular curve, preprint 2026, hexagon:2611.00940v3.

\vskip .2cm\noindent
[BZ] M.~Boggi and P.~Zalesskii, Finite subgroups of the profinite completion 
of good groups, {\it Bull. London Math. Soc.} {\bf 57} (2025), 236-255. 

\vskip .2cm\noindent
[D] V.G.~Drinfeld, On quasitriangular quasi-Hopf algebras and a group closely connected 
with ${\rm Gal}(\overline{\Q}/\Q)$, {\it Leningrad Math. J.} {\bf 2} no. 4 (1991), 829-860.

\vskip .2cm\noindent 
[F] H.~Furusho, {\it Pentagon and hexagon equations},
Ann. of Math. (2) {\bf 171} (2010), no.~1, 545--556.

\vskip .2cm\noindent
[GDH] G.~Gonz\'alez-D\'\i ez and W.J.~Harvey, Moduli of Riemann surfaces with symmetry, 
in {\it Discrete Groups and Geometry}, London Mathematical Society Lecture 
Note Series {\bf 173}, Cambridge University Press, 1992, 75-93.

\vskip .2cm\noindent
[HLS] A.~Hatcher, P.~Lochak and L.~Schneps, On the Teichm\"uller tower of mapping 
class groups, {\it J. reine angew. Math.} {\bf 521} (2000), 1-24.

\vskip .2cm\noindent
[HS] D.~Harbater and L.~Schneps, Fundamental groups of 
moduli and the Grothendieck-Teichm\"uller group, {\it Trans. Amer. Math. Soc.} 
{\bf 352} no. 7 (2000), 3117-3148.

\vskip .2cm\noindent
[HR] W.~Herfort and L.~Ribes, Torsion elements and centralizers in free 
products of profinite groups, {\it J. Reine Angew. Math.} {\bf 358} 
(1985), 155-161. 

\vskip .2cm\noindent
[LNS] P. Lochak, H. Nakamura and L. Schneps,
On a new version of the Grothendieck-Teichm\"uller group,
C. R. Acad. Sci. Paris S\'er. I Math. 325 (1997), 11--16.

\vskip .2cm\noindent
[LS] P.~Lochak and L.~Schneps, Open problems in Grothendieck-Teichm\"uller theory, in 
{\it Problems on Mapping Class Groups and Related Topics} (B. Farb, ed.), 
{\it Proc. Sympos. Pure Math.} {\bf 74}, Amer. Math. Soc., Providence, RI, 2006, 165-186. 

\vskip .2cm\noindent
[N] H. Nakamura, Limits of Galois representations
in fundamental groups along maximal degeneration of marked
curves, I, Amer. J. Math. 121 (1999), 315--358
(IAS preprint, 1996).

\vskip .2cm\noindent
[NS] H.~Nakamura and L.~Schneps, On a subgroup of the Grothendieck-Teichm\"uller
group acting on the tower of profinite Teichm\"uller modular groups, 
{\it Invent. Math.} {\bf 141} (2000), 503-560.

\vskip .2cm\noindent
[S1] L.~Schneps, Special loci in moduli spaces of curves, in {\it Galois Groups 
and Fundamental Groups}, MSRI Publications, vol. {\bf 41} (2003), 217-275.

\vskip .2cm\noindent
[S2] L.~Schneps, Automorphisms of curves and their role in Grothendieck-Teichm\"uller theory, {\it Math. Nachr.} {\bf 279} (2006), 656-671.

\bye